\documentclass[10pt,letterpaper,reqno]{amsart}
\usepackage[T1]{fontenc}
\usepackage{lmodern,mathtools,amssymb,microtype}
\usepackage[letterpaper,textwidth=15cm,textheight=23cm,centering,headheight=12pt,headsep=13pt]{geometry}
\usepackage{xcolor}
\definecolor{refblue}{RGB}{27,64,128}
\usepackage[colorlinks=true,linkcolor=refblue,citecolor=refblue,urlcolor=black,
pdfauthor={Yunpeng Zhu},
pdftitle={Elton's near unconditionality constant},
pdfsubject={Weakly null sequences and partial unconditionality.}]{hyperref}
\newtheorem{theorem}{Theorem}[section]
\newtheorem{lemma}[theorem]{Lemma}
\newtheorem{proposition}[theorem]{Proposition}
\newtheorem{corollary}[theorem]{Corollary}
\newtheorem{question}{Question}
\theoremstyle{remark}
\newtheorem{remark}[theorem]{Remark}
\theoremstyle{definition}
\newtheorem{definition}[theorem]{Definition}
\newcommand{\N}{\mathbb N}
\newcommand{\F}{\mathbb F}
\newcommand{\K}{\mathcal K}
\newcommand{\B}{\mathcal P}
\newcommand{\res}[2]{{#1}\vert_{#2}}
\newcommand{\U}{\mathcal U}
\newcommand{\one}{\mathbf 1}
\newcommand{\chc}{\mathsf L}
\newcommand{\ord}{\preccurlyeq}
\newcommand{\rk}{\operatorname{rk}}
\newcommand{\re}{\operatorname{Re}}

\newcommand{\supp}{\operatorname{supp}}
\newcommand{\osc}{\operatorname{osc}}
\title{Elton's near unconditionality constant}
\author[Yunpeng Zhu]{Y. Zhu}
\address{Institute for Advanced Study in Mathematics of HIT, Harbin Institute of Technology, Harbin 150001, China}
\email{24s012030@stu.hit.edu.cn}
\date{}
\subjclass[2020]{Primary 46B15. Secondary 05D10, 41A65}
\keywords{Elton's theorem, quasi-greedy sequences, Ramsey theory}
\begin{document}
\begin{abstract}
We prove that the optimal constants in Elton's near unconditionality
theorem satisfy $\sup_{0<\delta\le1}K(\delta)=2$ for both real and
complex Banach spaces. For every $\varepsilon>0$, each normalized
weakly null sequence has a quasi-greedy subsequence with projection
constant at most $2+\varepsilon$. No constant below $2$ works for
all such sequences. Both upper bounds rely on a decomposition theorem
for compact families of finitely supported sequences over a finite
alphabet.
\end{abstract}
\maketitle
\markboth{YUNPENG ZHU}{ELTON'S NEAR UNCONDITIONALITY CONSTANT}

\section{Introduction}

For real scalars, Elton's theorem
\cite[Theorem~1.1 and the following paragraph]{dosz} gives, for
each $0<\delta\le1$, a constant $C$ such that every normalized
weakly null sequence admits a basic subsequence $(x_i)$ with basis
constant at most $C$ satisfying
\begin{equation}\label{elton}
 \Big\|\sum_{i\in E}a_i x_i\Big\|
 \le C\Big\|\sum_i a_i x_i\Big\|
 \quad\big(\|a\|_\infty\le1,\ E\subseteq\{i:|a_i|\ge\delta\}\big)
\end{equation}
for all finitely supported $a$. Let $K(\delta)$ be the infimum of such $C$.
The estimate following \cite[Theorem~1.1]{dosz} and the example
in \cite[Example~8.7]{dosz} yield
\[
 K(\delta)=O(\log(1/\delta))\quad(\delta\downarrow0),
 \qquad K(1/4)\ge5/4 .
\]
Dilworth, Odell, Schlumprecht and Zs\'ak asked the following question
about \emph{Elton's near unconditionality constant} (see Lopez-Abad
\cite[p.~297]{lopez} for the terminology).

\begin{question}[{\cite[Problem~1.2]{dosz}, cf.\ \cite[Problem~1, p.~299]{lopez}}]\label{question}
Is $\sup_{0<\delta\le1}K(\delta)<\infty$?
\end{question}

\begin{theorem}\label{main}
Over either the real or the complex scalar field,
\[
 \lim_{\delta\downarrow0}K(\delta)=\sup_{0<\delta\le1}K(\delta)=2.
\]
\end{theorem}

For fixed $\delta$ any $C>2$ works.
A single subsequence for all $\delta$ would then be suppression
unconditional by scaling and taking $\delta$ small, contrary to \cite{mr}.

For $k\in\N$ equip $\{0,\ldots,k\}^{\N}$ with the product
topology. Following \cite[Section~7, before Lemma~7.2]{dosz}, write
\[
 \res{\K}{M}=\{\res{x}{M}:x\in\K\}\subseteq\{0,\ldots,k\}^M.
\]
For $A\subseteq M$, $x\one_A$ agrees with $x$ on $A$ and vanishes
on $M\setminus A$.

\begin{theorem}\label{compact}
Let $\K\subseteq\{0,\ldots,k\}^{\N}$ be a compact family of finitely
supported sequences. Then there exist an infinite $M\subseteq\N$
and an integer $h\geq0$ such that for every $x\in\res{\K}{M}$
and $A\subseteq\operatorname{supp}x$, there exists $D\subseteq A$
satisfying
\begin{equation}\label{decomp}
 |D|\leq h,\qquad x\one_{A\setminus D},\ x\one_D\in\res{\K}{M}.
\end{equation}
\end{theorem}

Since $A=(A\setminus D)\mathbin{\dot\cup}D$, for all weights $w_i\ge0$ we have
\begin{equation}\label{halftrace}
 \max_{\substack{B\subseteq A\\x\one_B\in\res{\K}{M}}}
      \sum_{i\in B}w_i
 \overset{\text{\eqref{decomp}}}{\ge}\frac12\sum_{i\in A}w_i .
\end{equation}
The factor $1/2$ is sharp uniformly over finite alphabets.
Even for $k=2$, no single $h$ works for all families (Remark~\ref{sharpcompact}).

\newpage
When $A$ lies in a single nonzero colour class of $x$,
\cite[Lemma~7.2]{dosz} gives $x\one_A\in\res{\K}{M}$ after thinning.
Arvanitakis \cite[Remark~2.1, p.~70]{arv} asked about simultaneous
deletions for two colours.
Dilworth et al.\ \cite[second remark after Theorem~7.3]{dosz}
showed that one piece need not suffice even when $k=2$.
Theorem~\ref{compact} allows all values at once.

The Matching Lemma \cite[Theorem~2.2]{dosz} compares successive
classes by initial segments. A sufficient condition for bounded
$K'$ in \cite[Proposition~8.2]{dosz} requires inclusion of whole
classes of a prescribed total weight. In \eqref{decomp} a class may
meet both pieces.

For the upper estimate we partition the coefficient disk into
small cells. Lemma~\ref{realize} yields two unit vectors whose sum
approximates the selected coordinates. Lemma~\ref{outside} controls
the contribution of the remaining coordinates. For the reverse
estimate we renorm $c_0$ for each integer $q\ge4$ and prove
\begin{equation}\label{lowerintro}
                  K(q^{-q})\ge\frac{2}{1+4/q}.
\end{equation}
Every retained coefficient is strictly larger in modulus than
every discarded one. This also gives the lower bound for greedy
projections.

We answer two further questions from \cite{dosz}.

\begin{question}[{\cite[Problem~1.5]{dosz}}]\label{qgreedy}
\textup{(i)} Does every normalized weakly null sequence admit a
quasi-greedy subsequence?
\textup{Compare the formulation in \cite[Problem~1.4, p.~7]{aa}.}

\textup{(ii)} Does every infinite-dimensional Banach space contain
a quasi-greedy basic sequence?
\textup{See also \cite[Conjecture~1, p.~347]{bed}, \cite[Problem~1.3, p.~7]{aa}
and \cite[Problem~9, p.~12]{aat}.}
\end{question}

\begin{question}[{\cite[Problem~5.1]{dosz}}]\label{qzero}
Does every sequence equivalent to the unit vector basis of $c_0$
have a suppression unconditional subsequence with a constant
independent of the equivalence constant?
\end{question}

Section~\ref{proofs} proves Theorems~\ref{compact} and~\ref{main}
and estimates $2-K(\delta)$. The bound on $|D|$ in \eqref{decomp}
is used for greedy projections and for bounded oscillation.
For Questions~\ref{qgreedy}(i) and~\ref{qzero}, Corollaries~\ref{quasi}
and~\ref{c0} show that the infimum of the uniform bounds is $2$.
Corollary~\ref{quasi} also answers Question~\ref{qgreedy}(ii) affirmatively.
Section~\ref{consequences} treats the other constants, $C(S)$,
$\ell_1$ subsets and bounded oscillation.

\section{Preliminaries}\label{prelim}

All Banach spaces are over $\F=\mathbb R$ or $\mathbb C$.

\subsection{Sequences and projections}
We follow \cite[Sections~1.1 and~1.3]{ak} for basic sequences and write
$\N=\{1,2,\ldots\}$.
Write $B_X$ for the closed unit ball of $X$.
For $u\ne0$, \cite[Theorem~5.8(b)]{fol} gives a norming functional
$f\in B_{X^*}$ with $f(u)=\|u\|$. For $u=0$ take $f=0$.
A sequence $(x_i)$ is
\emph{normalized} if $\|x_i\|=1$ and \emph{weakly null} if
$f(x_i)\to0$ for all $f\in X^*$. It is \emph{basic} if it is a
Schauder basis for its closed linear span. Unless stated otherwise, coefficients have finite support
$\supp a=\{i:a_i\ne0\}$ and are extended by zero.
For $u=\sum_i a_ix_i$ on a basic sequence and finite $E\subset\N$ put
\[
 P_Eu=\sum_{i\in E}a_ix_i,\qquad
 b=\sup_m\|P_{[1,m]}\|.
\]
Here $b$ is the basis constant and $P_\varnothing=0$.
We also use tail projections on finite sums.

For $\tau>0$ apply \cite[Section~2, Lemma~1, p.~718]{ros} to a normalized
weakly null sequence with $Y=X^*$, which $1$-norms $X$ by Hahn--Banach.
Taking $0<\gamma<\tau/(1+\tau)$ as the error gives
$b\le(1-\gamma)^{-1}<1+\tau$. Inserting zeros shows that the
same bound holds on every further subsequence. In particular, for $b<2$,
\begin{equation}\label{coord}
 |a_i|=\|(P_{[1,i]}-P_{[1,i-1]})u\|\le2b\|u\|\le4\|u\|.
\end{equation}

\subsection{Two normalizations}
A normalized basic sequence is \emph{nearly unconditional} if
for each $0<\delta\le1$ it satisfies \eqref{elton} for some
$C$ depending on $\delta$ \cite[Section~1, before Theorem~1.1]{dosz}.
Over $\mathbb R$, \cite[Theorem~1.1, p.~4]{aab} gives one subsequence
with $C\le C_0(1-\log\delta)$ for all $\delta$, where $C_0$ is universal. Following \cite[Definition~4.1]{dosz},
for fixed $0<\delta\le1$ let
$K(\delta)$ and $K'(\delta)$ be the
infima of $M$ such that every normalized weakly null sequence
has a basic subsequence satisfying
\begin{equation}\label{projdef}
                         \|P_Eu\|\le M\|u\|
\end{equation}
for $E\subseteq\{i:|a_i|\ge\delta\}$ under the respective normalizations
\[
 K(\delta):\quad \|a\|_\infty\le1,\qquad
 K'(\delta):\quad \|u\|\le1 .
\]
Requiring the basis
constant to be at most $M$ gives the same infima. For $M>1$ one
first takes a subsequence with basis constant below $M$, a bound
inherited by all further subsequences. We use the same convention
for the constants in Section~\ref{consequences}.

We call a basic sequence \emph{$M$-suppression unconditional} if
$\sup_{E\text{ finite}}\|P_E\|\le M$, using the projections of
\cite[pp.~2--3]{aab}. It is equivalent to the unit vector basis
of $c_0$ if, for some $0<A\le B$,
\begin{equation}\label{c0bounds}
 A\|a\|_\infty\le\Big\|\sum_i a_ix_i\Big\|\le B\|a\|_\infty
 \qquad(a\text{ finitely supported}).
\end{equation}
We use $B/A$ as the equivalence bound
\cite[Section~5, before Theorem~5.2]{dosz}.
This implies weak nullity. Indeed, choosing phases gives
\begin{equation}\label{weakc}
 \sum_{i=1}^m |f(x_i)|
 =\sup_{|c_i|\le1}\Big|f\Big(\sum_{i=1}^m c_i x_i\Big)\Big|
 \overset{\text{\eqref{c0bounds}}}{\le}B\|f\|\qquad(f\in X^*).
\end{equation}

\subsection{Quasi-greedy sequences}
We use the definitions in \cite[p.~4, after Theorem~1.3]{aab}.
For $u=\sum_i a_i x_i$ convergent, a nonempty finite set $E$ is
\emph{greedy} for $u$ if
\[
                \min_{i\in E}|a_i|\ge\sup_{i\notin E}|a_i|.
\]
A basic sequence is \emph{quasi-greedy} if the ratios
$\|P_Eu\|/\|u\|$ are bounded over all $u\ne0$ and all greedy
sets $E$ for $u$. We use the constant for the selected part.
Let $Q$ be the least $C$ such that for each
$\varepsilon>0$, every normalized weakly null sequence has a basic
subsequence satisfying
\begin{equation}\label{qdef}
                    \|P_Eu\|\le(C+\varepsilon)\|u\|
                    \qquad(E\text{ greedy for }u).
\end{equation}
Equivalently, $Q$ is the infimum of the uniform subsequence bounds.
The subsequence may depend on $\varepsilon$.

\subsection{Repeated averages}
For finite $F$ and nonempty $G$ write $F<G$ when $F=\varnothing$
or $\max F<\min G$. We identify an index with its singleton.
We use the repeated averages of Argyros, Mercourakis and Tsarpalias
\cite{amt} at finite orders, following \cite[Definition~4.14]{bc}.
Write $e_i$ for the $i$th unit vector of $c_0$ and $e_i^*$ for
evaluation at $i$.
An order-zero block is a singleton $F=\{i\}$ with mass $\mu_F=e_i^*$.
An order-$(j+1)$ block and its probability measure are given by
\begin{equation}\label{average}
 F=\bigcup_{k=1}^d F_k,\qquad F_1<\cdots<F_d,\qquad
 d=\min F,\qquad \mu_F=\frac1d\sum_{k=1}^d\mu_{F_k},
\end{equation}
where the $F_k$ have order $j$. We regard $\mu_F$ as a functional on
$c_0$ and write $\mu_F(G)=\mu_F(\one_G)$ for its mass on $G$.
Every infinite subset of $\N$ begins with a unique block of
each prescribed order. Indeed, its minimum determines $d$ in
\eqref{average}, and induction determines the $d$ consecutive
blocks in the enumeration of that subset.

\subsection{Finite initial segments}\label{initial}
For infinite $N\subseteq\N$, write $[N]^l$ for its $l$-element sets
and $[N]^\omega$ for its infinite subsets, topologized by increasing enumerations.
Enumerating $N$ identifies $[N]^\omega$ with the Borel subspace
of $2^\omega$ consisting of infinite sets. Thus for each Borel
subset of $[N]^\omega$, Galvin--Prikry \cite[Theorem~2]{gp} gives
an infinite $M\subseteq N$ with $[M]^\omega$ contained in that
subset or disjoint from it.
Applying this successively to the colour classes gives a monochromatic
$[M]^\omega$ for any finite Borel colouring.

A \emph{front} $\B$ on $N$ is a family of nonempty finite
subsets of $N$ such that each $L\in[N]^\omega$ has exactly one
initial segment $p(L)\in\B$. We use \cite[Definition~1.20, p.~12]{tod}
with the empty set excluded. No member can be a proper initial
segment of another, since each extends to an infinite set.
Write $\B(M)=\{p\in\B:p\subseteq M\}$ for $M\in[N]^\omega$.
Since $L\mapsto p(L)$ is locally constant, a finite colouring of
$\B$ induces a Borel colouring of $[N]^\omega$. It is therefore
constant on some $\B(M)$, as each $p\in\B(M)$ extends to an infinite
subset of $M$. This includes colourings of sets of fixed finite size.

If every infinite subset contains a finite set supporting a
counterexample, let $p(L)$ be the shortest initial segment of $L$
supporting one. Such a segment exists by inserting zero coefficients.
Whether a segment qualifies depends only on that segment, so the
$p(L)$ form a front. We use this also with a fixed preceding set.

The pointwise closure of $\{\one_p:p\in\B\}$ consists of finitely
supported sequences. Indeed, if $\one_{p_j}\to\one_L$ with $L$
infinite, then eventually $p(L)$ is an initial segment of $p_j$.
Uniqueness forces $p_j=p(L)$, a contradiction.

We deduce an estimate on complements of finite sets from the
estimate on complements of infinite sets in \cite[Lemma~2.6]{dosz}.

\begin{lemma}\label{outside}
Let $\B$ be a front on $N$ and let $(z_p)_{p\in\B}$ have compact
pointwise closure in $c_0(N)$. For every $\eta>0$ some $M\in[N]^\omega$
satisfies
\begin{equation}\label{off}
 \sum_{i\in M\setminus p}|z_p(i)|\le\eta\qquad(p\in\B(M)).
\end{equation}
In particular one may take $z_p(i)=|f_p(x_i)|$ for a weakly null
sequence $(x_i)$ in $X$ and $f_p\in B_{X^*}$.
\end{lemma}

\begin{proof}
The map $L\mapsto |z_{p(L)}|$ is locally constant and its range
has compact metrizable pointwise closure in $c_0(N)$. Thus
\cite[Lemma~2.6]{dosz} gives $M\in[N]^\omega$ with
\[
 \sum_{i\in M\setminus L}|z_{p(L)}(i)|\le\eta\qquad(L\in[M]^\omega).
\]
For $p\in\B(M)$ and $m>\max p$, take $L=p\cup(M\cap(m,\infty))$.
Then $p(L)=p$ and $M\setminus L=(M\cap[1,m])\setminus p$.
Letting $m\to\infty$ proves \eqref{off}.

For the last assertion, $f\mapsto (|f(x_i)|)_{i\in N}$ is continuous
from the weak-star compact ball $B_{X^*}$ \cite[Theorem~5.18]{fol}
to the product space, and weak nullity puts its image in $c_0(N)$.
\end{proof}

\subsection{Trees and terms}
A rooted tree is well founded if it has no infinite branch.
We use the rank recursion for well-founded trees, as in the case
of barriers in \cite[p.~13, (1.1)]{tod}.
Every strict descendant lies at or below a child, so
\[
 \rk(v)=\sup\{\rk(w)+1:w\text{ is a child of }v\},
 \qquad\sup\varnothing=0 .
\]
The rank of the tree is that of its root.
A quasi-order is a \emph{well-quasi-order}
if every infinite sequence has an earlier member below a later one
\cite[Definition~3.2, p.~74]{bowler}.

We use the finite-label form of Laver's theorem \cite{lav}
stated in \cite[Theorem~3.5, pp.~74--75]{bowler}. Countable rooted trees with vertex labels
in a fixed finite set are well-quasi-ordered by label-preserving rooted
topological embedding. Each edge maps to a nontrivial path
directed away from the root, by the definition in
\cite[Section~2, p.~73]{bowler}.
Hence we obtain a label-preserving injection sending each child to
a strict descendant of the image of its parent. We use only this
consequence and impose no condition on child indices.

By Zorn's lemma extend the cofinite filter on $\N$ to a maximal
proper filter $\U$. It is a free ultrafilter, since it contains every cofinite
set and therefore no finite set \cite[pp.~4--6]{tod}.
A property holds for \emph{almost all} $n$ if its truth set belongs
to $\U$. We call such sets \emph{large}. They include all cofinite
sets and are closed under finite intersections. For each $H\subseteq\N$
exactly one of $H$ and its complement is large.

We introduce the following notation for the proof of
Theorem~\ref{compact}. Fix a finite alphabet $\Sigma$ with
$0\notin\Sigma$. Paths run from the root to a leaf.
A \emph{term} is a countable well-founded rooted tree
whose vertices have one of three types
\[
 \one\quad\text{(leaf)},\qquad
 aP\quad\text{(letter $a$ with child $P$)},\qquad
 \chc_nP_n\quad\text{(choice of a child $n\in\N$)}.
\]
The leaf and choice labels are distinct and outside $\Sigma$.
The operator $\chc$ is formal. We use the convention $0P=P$.

\begin{definition}\label{comparison}
The relation $\ord$ is given by the following recursive rules, where
$a\in\Sigma$. A comparison holds precisely when at least one rule
gives it.
\begin{equation}\label{rules}
 \begin{aligned}
 &\one\ord Q,\\
 &P\ord Q\quad\Longrightarrow\quad P\ord aQ,\quad aP\ord aQ,\\
 &P_n\ord Q\text{ for almost all }n
                   \quad\Longrightarrow\quad\chc_nP_n\ord Q,\\
 &P\ord Q_n\text{ for almost all }n
                   \quad\Longrightarrow\quad P\ord\chc_nQ_n .
 \end{aligned}
\end{equation}
\end{definition}

In Definition~\ref{comparison} each premise decreases at least
one rank and increases neither.
Each of the last two rules chooses a branch on just one side.
Without choices, $P\ord Q$ means that $P$ is a subsequence of
$Q$ as a finite word.

An \emph{expansion} of $P$ records, for each letter vertex $a$,
whether it is doubled to $aa$ or left single. The single vertices
are the \emph{exceptions}. Choices and branch indices are unchanged.
Write $\Delta P$ for the expansion with no exceptions.

A \emph{position} in a term is a selection of letter vertices meeting
each root-to-leaf path exactly once. Two positions are \emph{ordered}
if the first precedes the second on every path.

For example, let $P=\chc_n a^n\one$, where $a^n$ denotes
$n$ copies of $a$. Then $\Delta P\ord P$ by \eqref{rules}, since
for each $n$ the set $\{i:i\ge2n\}$ is cofinite.

\section{Compact families and Elton's constants}\label{proofs}

To prove Theorem~\ref{compact} we encode a putative counterexample by
a tree. We first show that doubling all but a bounded number of letters
per path produces a term below the original one. The doubled letters
will give the first piece of \eqref{decomp} and the exceptions the second.

\subsection{Comparison and expansion of terms}

\begin{lemma}\label{wqo}
The relation $\ord$ is a well-quasi-order on the terms over any fixed
finite alphabet. For every sequence $(P_n)$ of terms,
\begin{equation}\label{large}
 P_n\ord\chc_iP_i \qquad\text{for almost all }n .
\end{equation}
\end{lemma}

\begin{proof}
Suppose $P\ord Q\ord R$. We prove transitivity by induction on the
three ranks in the coordinatewise order. Fix a rule in \eqref{rules}
witnessing each comparison. If $P=\one$ we are done.
If the first comparison uses the left choice rule, then
\[
 P_n\ord Q\ord R\ \text{ for almost all }n
 \ \overset{\text{induction}}{\Longrightarrow}\
 P_n\ord R\ \text{ for almost all }n
 \ \overset{\text{\eqref{rules}}}{\Longrightarrow}\ P\ord R .
\]
Similarly, if the second comparison uses the right choice rule
or skips the first letter of $R$, apply induction and restore that
rule. In all remaining cases both rules act on $Q$, so $Q\ne\one$.
If $Q=\chc_n Q_n$, intersect the two large sets to get
$P\ord Q_n\ord R$ for some $n$ and apply induction.
If $Q=aQ'$, then $R=aR'$ and induction gives
\[
 \begin{aligned}
 P\ord Q'\ord R' &\ \Longrightarrow\ P\ord R'\ \Longrightarrow\ P\ord aR',\\
 P=aP',\quad P'\ord Q'\ord R' &\ \Longrightarrow\ aP'\ord aR'.
 \end{aligned}
\]
These cases exhaust \eqref{rules}.

To apply Laver's theorem, retain the root, the child of each retained
letter and a large set of children at each retained choice.
First consider only terms admitting such a pruning with
\begin{equation}\label{prune}
 P_v\ord P_v,\qquad P_u\ord P_v\quad(u\text{ a retained child of }v),
\end{equation}
where subscripts refer to the original subterms. Let $e$ embed
one such pruning into another as in Section~\ref{prelim}.
We prove $P_v\ord Q_{e(v)}$ by induction from the leaves.
At a letter $a$ with child $u$, write $w$ for the child of $e(v)$.
Since $e(u)$ is at or below $w$, transitivity and \eqref{prune} give
\[
 P_u\ord Q_{e(u)}\ord Q_w
 \ \overset{\text{\eqref{rules}}}{\Longrightarrow}\
 P_v=aP_u\ord aQ_w=Q_{e(v)} .
\]
At a choice, $P_u\ord Q_{e(u)}\ord Q_{e(v)}$ for almost all children,
so the left choice rule applies. Moving up to the target root
gives $P\ord Q$. Thus Laver's theorem gives the well-quasi-order
on this class.

For any sequence in this class we claim
\[
 I=\{n:\{i:P_n\ord P_i\}\in\U\}\in\U .
\]
Otherwise, starting in $\N\setminus I$, we could choose
\[
 n_{k+1}>n_k,\qquad
 n_{k+1}\in(\N\setminus I)\cap\bigcap_{j\le k}\{i:P_{n_j}\not\ord P_i\}.
\]
Every intersection is large, so this would give a sequence with no increasing pair.
The right choice rule now gives \eqref{large} whenever the children
admit the required prunings.

Finally, induct on rank to obtain \eqref{prune} for every term.
A leaf is immediate. At a letter use $P\ord P\Rightarrow
P\ord aP,\ aP\ord aP$. At a choice retain the children in
\eqref{large} with their prunings. The left choice rule then gives
$\chc_n P_n\ord\chc_n P_n$.
\end{proof}

By \eqref{large}, transitivity and the choice rules,
\begin{align}
 \chc_nP_n\ord Q
 &\quad\Longleftrightarrow\quad P_n\ord Q
                         \text{ for almost all }n,\label{open}\\
 P_n\ord Q_n\text{ for almost all }n
 &\quad\Longrightarrow\quad\chc_nP_n\ord\chc_nQ_n.\label{mono}
\end{align}
For \eqref{mono}, use $P_n\ord Q_n\overset{\text{\eqref{large}}}{\ord}
\chc_i Q_i$ for almost all $n$. At a common first letter,
\begin{equation}\label{cancel}
 aP\ord aQ\quad\Longleftrightarrow\quad P\ord Q .
\end{equation}
Indeed, skipping $a$ gives $P\ord aP\ord Q$, and retaining it gives
$P\ord Q$ directly.
A common relabelling preserves comparison by induction on
\eqref{rules}. Deleting any collection of letters gives a smaller
term by \eqref{mono} and the letter rules.

For the next lemma let $\star$ be a letter outside $\Sigma$.

\begin{lemma}\label{star}
Select one position in $W$ and two ordered positions in $V$, all
carrying the same letter $a$. Replace the selected letter in $W$
by $\star$ to get $W_*$. Replacing just the first or just the second
selected letter in $V$ gives $V_1,V_2$, respectively. Then
\[
 W_*\ord V_1,\quad W_*\ord V_2
 \quad\Longrightarrow\quad W^+\ord V,
\]
where $W^+$ doubles the selected letter in $W$ and makes no other
change.
\end{lemma}

\begin{proof}
Induct on the two ranks. At a choice in $W_*$ use \eqref{open}
in both comparisons. At a choice in $V$ with a letter in $W_*$,
both comparisons must choose on the right. In either case intersect
the large sets, apply induction and restore the choice by \eqref{rules}.

Suppose both roots are letters. If the target root is unmarked,
cancel it in both comparisons by \eqref{cancel} when it agrees
with the source root, and skip it in both otherwise. Induction
and the letter rules give $W^+\ord V$.

At the first selected position write
\[
 V_1=\star Q,\qquad V_2=aQ_*,\qquad V=aQ .
\]
A term with a $\star$ on every path cannot lie below a star-free
term, by induction on \eqref{rules}. Hence $W_*$ cannot skip the
first letter of $V_1$, so $W_*=\star P$. In $V_2$ it must skip $a$.
Relabelling $\star$ by $a$ now gives
\[
 \star P\ord aQ_*\ \Longrightarrow\ \star P\ord Q_*
 \ \Longrightarrow\ aP\ord Q\ \Longrightarrow\ W^+=aaP\ord aQ=V .
 \qedhere
\]
\end{proof}

\begin{theorem}\label{expand}
Every term $P$ has an expansion $P^+\ord P$ and an integer $h\ge0$
such that every path has at most $h$ exceptions.
\end{theorem}

\begin{proof}
Induct on $\rk P$. At a leaf take $h=0$. At $aQ$ leave the first
letter single and use the expansion of $Q$.

Let $P=\chc_nP_n$. By \eqref{large} the set
$I=\{n:P_n\ord P\}$ is large. For each $n\in I$ minimize
\begin{equation}\label{min}
 k_n=\min\{k:\text{some expansion }W_n\ord P\text{ of }P_n
                 \text{ has at most }k\text{ exceptions per path}\}.
\end{equation}
The minimum exists by induction and transitivity. Fix a minimizer
$W_n$. The common target $P$ will allow us to compare different $n$.

\smallskip
\emph{The exceptions on a path.}
Colour each leaf of $W_n$ by its ordered word of exceptions.
Propagate colours towards the root, copying the child's colour at a
letter and the unique colour occurring on a large set of children at
a choice. There are only finitely many colours. Retain just the
children having the parent colour. Every retained path now has the
same exceptional word.

At each choice fill the missing indices by copies of a retained child
with its marks, working from the leaves upwards. Call the result
$V_n$. In a second completion restore the omitted subtrees of $P_n$
with all their letters doubled. Both completions agree with $W_n$
on the retained part. All three terms lie below one another, even after identical
changes on the retained part. Indeed, induct upwards on the retained
tree, using the letter rules and, at a choice, \eqref{mono} in both
directions on the large set of retained children.

The second completion is an expansion of $P_n$ below $P$.
Each retained prefix extends to a retained leaf, and a path leaving
the pruning acquires no further exceptions. Thus the common word
has length exactly $k_n$ by \eqref{min}. In $V_n$ the $j$th exceptions
form a position, since the index of an exception is determined by its
ancestors. Its letter is the $j$th letter of the common word. Thus
\begin{equation}\label{critical}
 V_n\ord P,\qquad
 V_n\text{ with its $j$th exception doubled}\not\ord P
 \quad(1\le j\le k_n).
\end{equation}
Indeed, double that position also in the second completion wherever
it occurs. A path leaving earlier has at most $j-1$ exceptions.
All other paths lose one. By the comparison of completions, if the
modified $V_n$ lay below $P$, so would an expansion of $P_n$ with at
most $k_n-1$ exceptions per path, contradicting \eqref{min}.

\smallskip
\emph{A uniform bound.}
If the $k_n$ were unbounded, some letter $a$ would occur unboundedly
often in the exceptional words. Choose $V^{(m)}$ among the $V_n$
with at least $m$ exceptional positions labelled $a$.

Mark one of these positions by $\star$ in each $V^{(m)}$ to form
$H_m$, inductively avoiding $H_j\ord H_m$ for $j<m$. Each $H_j$
excludes at most one marking. Indeed, two such markings yield
\[
 (V^{(j)}\text{ with the chosen position doubled})
 \overset{\text{Lemma~\ref{star}}}{\ord}V^{(m)}
 \overset{\text{\eqref{critical}}}{\ord}P ,
\]
contrary to \eqref{critical}. At least $m-(m-1)=1$ marking remains.
The resulting sequence contradicts Lemma~\ref{wqo} over
$\Sigma\cup\{\star\}$.

Thus $h=\sup_{n\in I}k_n<\infty$. Take $W_n$ on $I$ and $\Delta P_n$
elsewhere. The left choice rule puts the resulting expansion below $P$.
\end{proof}

\subsection{Decomposition of compact families}

\begin{proof}[Proof of Theorem~\ref{compact}]
Assume $\K\ne\varnothing$ and put $\Sigma=\{1,\ldots,k\}$. We first
describe how comparisons of terms give simultaneous restrictions on
coordinates of members of $\K$.

\smallskip
\emph{Restrictions at a common index.}
For compact $C\subseteq\K$ write $C[n,a]=\{x\in C:x_n=a\}$.
Define $C\models Q$ recursively by
\[
 \begin{aligned}
 C\models\one&\iff C\ne\varnothing,\\
 C\models aQ&\iff C[n,a]\models Q\quad\text{for almost all }n
                                  \quad(a\ne0),\\
 C\models\chc_i Q_i&\iff C\models Q_i\quad\text{for almost all }i.
 \end{aligned}
\]
Induction gives nonemptiness of $C$ whenever $C\models Q$ and
preservation under enlargement of $C$. Applying \eqref{rules}
inductively therefore yields
\begin{equation}\label{truth}
 C\models Q,\quad C\subseteq C'\subseteq\K,\quad P\ord Q
 \quad\Longrightarrow\quad C'\models P\qquad(C'\text{ compact}).
\end{equation}
For a skipped letter use $C[n,a]\subseteq C$.

We need to use the same index for a letter and the choice following
it. With $0Q=Q$ we claim, for $0\le a\le k$,
\begin{equation}\label{diagstep}
 C\models a\chc_i Q_i\quad\Longrightarrow\quad
 C[n,a]\models Q_n\quad\text{for almost all }n .
\end{equation}
Put $Q=\chc_i Q_i$. Since $Q_n\ord Q$ for almost all $n$ by
\eqref{large}, it suffices by \eqref{truth} to have
$C[n,a]\models Q$ for almost all $n$. For $a\ne0$ this is the
definition.

For $a=0$, use the fact that a finite union of compact sets satisfies
a term only if one member does. This follows by induction, since
at a letter or choice one member works on a large set of indices.
Put $I=\{n:C[n,0]\not\models Q\}$. Since $C\models Q$, for every
finite $J\subseteq I$ we have
\[
 C\ne\bigcup_{n\in J}C[n,0]\quad\Longrightarrow\quad
 \bigcap_{n\in J}(C\setminus C[n,0])\ne\varnothing .
\]
These sets are closed in $C$. By compactness $I\subseteq\supp x$
for some $x\in C$, so $I$ is finite. This proves \eqref{diagstep}.

\smallskip
\emph{Reduction to finite restrictions.}
For a word $u:H\to\{0,\ldots,k\}$ on a finite set $H\subset\N$, put
\[
 F(u)=\{x\in\K:x_i=u_i\ \text{for all }i\in\supp u\}.
\]
The set $F(u)$ tests only the nonzero coordinates. To test all
coordinates, initially mark $u$ if $H\ne\varnothing$, $F(u)\ne\varnothing$
and no $y,z\in\K$ satisfy
\begin{equation}\label{pair}
 (y_i,z_i)\in\{(u_i,0),(0,u_i)\}\quad(i\in H),\qquad
 |\supp z\cap H|\le\min H.
\end{equation}
To each such $u$ assign the term $\one$.

Write $u(n,a)$ for the extension by $a$ at $n>\max H$, with
$\max\varnothing=0$. At each successor stage mark every remaining
$u$ for which some fixed $a$ makes $u(n,a)$ already marked for
almost all $n$. Record such an $a$ and the corresponding large set,
and assign to $u$ the term
\begin{equation}\label{markedterm}
 P=a\chc_nP_n,
\end{equation}
where $P_n$ is the earlier term of $u(n,a)$ on that set and $\one$
elsewhere. Take unions at limit stages. Since there are countably many words
and each strict successor stage adds a new one, the process
stabilizes at a countable stage.
Along recorded extensions the marking stage strictly decreases.
Hence the terms are well founded
and $F(u)\ne\varnothing$ for each marked $u$, since
$F(u(n,a))\subseteq F(u)$.

If the empty word remains unmarked, construct $M$ so that every
word on each finite initial segment $H$ of $M$ is unmarked. The
next index can be chosen in the large set
\[
 \bigcap_{u:H\to\{0,\ldots,k\}}\ \bigcap_{a=0}^k
              \{n>\max H:u(n,a)\text{ is unmarked}\}.
\]
For $x\in\res{\K}{M}$ and $A\subseteq\supp x$, each nonempty such
$H$ gives an unmarked $u=\res{(x\one_A)}H$. Any lift of $x$ to
$\K$ lies in $F(u)$, since $F(u)$ ignores zeros.
Thus the compact sets of pairs satisfying \eqref{pair} are nonempty
and nested, since $\min H=\min M$. A pair in their intersection gives
\[
 D=M\cap\supp z\subseteq A,\qquad |D|\le\min M,\qquad
 \res y M=x\one_{A\setminus D},\quad \res z M=x\one_D .
\]
It remains to rule out a mark at the empty word.

\smallskip
\emph{Excluding a mark at the root.}
Suppose the empty word has term $P$. By Theorem~\ref{expand} take
$P^+\ord P$ with at most $m$ exceptions per path. In $P$ keep
the letters chosen for doubling to form $R$ and the exceptions to
form $S$, preserving all choices in both terms. Deletion gives
\begin{equation}\label{two_terms}
 \Delta R\ord P^+\ord P,\qquad S\ord P .
\end{equation}
Since every path in $S$ has at most $m$ letters, there is a finite
word $W$ of length at most $m$ with $S\ord W\ord S$. Indeed, prepend
the root letter at a letter vertex. At a choice use the word common
to almost all children, possible since there are finitely many words.
Apply \eqref{mono} and $\chc_n W\ord W\ord\chc_n W$.

For a marked $u$ with term $P$, we prove the following two implications
by simultaneous induction on the pair of ranks of $P,Q$,
\begin{equation}\label{transfer}
 \left.
 \begin{array}{ll}
 \Delta Q\ord P, & Q\text{ any term},\quad\text{or}\\
 Q\ord P, & Q\text{ a finite word}
 \end{array}\right\}
 \quad\Longrightarrow\quad F(u)\models Q .
\end{equation}
The leaf case $Q=\one$ follows from $F(u)\ne\varnothing$. If
$Q=\chc_iQ_i$, then $\Delta Q_i\ord P$ for almost all $i$ by
\eqref{open}. Induction gives $F(u)\models Q_i$ on this large set.

Now $Q=bT$ with $b\ne0$. A term starting with a letter cannot
lie below $\one$ by \eqref{rules}, so \eqref{markedterm} applies.
If $b\ne a$, the source begins with $b$ and must skip
$a$ when $a\ne0$. In either case \eqref{rules} gives the same
comparison with $P_n$ for almost all $n$. At any such recorded
extension, induction gives $F(u(n,a))\models Q$, hence $F(u)\models Q$.

If $b=a$, the first comparison yields
\[
 aa\Delta T\ord a\chc_nP_n
 \ \overset{\text{\eqref{cancel}}}{\Longrightarrow}\
 a\Delta T\ord\chc_nP_n
 \ \overset{\text{\eqref{rules}}}{\Longrightarrow}\
 \Delta T\ord a\Delta T\ord P_n\quad\text{for almost all }n.
\]
For a finite word the second comparison gives
$T\ord\chc_nP_n$ by \eqref{cancel}, hence $T\ord P_n$ for almost
all $n$ because $T$ is empty or starts with a letter. Induction
in either case gives
\[
 F(u)[n,a]=F(u(n,a))\models T\quad\text{for almost all }n,
 \qquad\text{so } F(u)\models aT .
\]
This proves \eqref{transfer}. At the root, $F(\varnothing)=\K$ and
$W\ord S\ord P$ by \eqref{two_terms}. Thus
\[
 \Delta R\ord P,\quad W\ord P
 \ \overset{\text{\eqref{transfer}}}{\Longrightarrow}\
 \K\models R,\quad\K\models W
 \ \overset{\text{\eqref{truth}}}{\Longrightarrow}\
 \K\models R,\quad\K\models S .
\]

Start with $C=D=\K$. At each recorded prefix, $C,D$ are the
sections cut out by the assignments made so far and satisfy the
respective remaining subterms of $R,S$. Assign the next letter
$a$ as $(b,c)=(a,0)$ for a doubled letter, $(0,a)$ for an exception,
and $(0,0)$ for $a=0$. By \eqref{diagstep},
\[
 C\models b\chc_iR_i,\quad D\models c\chc_iS_i
 \ \Longrightarrow\
 C[n,b]\models R_n,\quad D[n,c]\models S_n
 \quad\text{for almost all }n .
\]
Intersect these two large sets with the recorded set of extensions.
Choose $n$ in the intersection, requiring $n>m$ on the first step.
Continue with $C[n,b]$ and $D[n,c]$. The marking stage decreases,
so we reach an initially marked word $u$ on a nonempty set $H$.
Both final sections satisfy $\one$. Any $y,z$ in them obey
\[
 (y_i,z_i)\in\{(u_i,0),(0,u_i)\}\quad(i\in H),\qquad
 |\supp z\cap H|\le m<\min H ,
\]
since only exceptions went to $S$. This contradicts the initial
marking in \eqref{pair} and proves \eqref{decomp}.
\end{proof}

\subsection{The upper estimate in Theorem~\ref{main}}

Given a front $\B$ on $N$ and labels $(\lambda_i^p)_{i\in p}$ for
$p\in\B$, a word \emph{occurs} on $D\subset N$ if it equals
$(\lambda_i^p)_{i\in D}$ in increasing order for some $p\supseteq D$
in $\B$.

\begin{lemma}\label{realize}
Let $\Sigma$ be a nonempty finite set and let $\lambda_i^p\in\Sigma$ for
$p\in\B$ and $i\in p$.
\begin{enumerate}
\item[\textup{(i)}] There are an infinite $M\subseteq N$ and an integer
$h\ge0$ such that for each $p\in\B(M)$ and $E\subseteq p$ there
are $s,t\in\B$ satisfying
\begin{equation}\label{real}
 \begin{gathered}
 E=(p\cap s)\mathbin{\dot\cup}(p\cap t),\qquad |p\cap t|\le h,\\
 \lambda_i^p=\lambda_i^s\quad(i\in p\cap s),\qquad
 \lambda_i^p=\lambda_i^t\quad(i\in p\cap t).
 \end{gathered}
\end{equation}
\item[\textup{(ii)}] Given $r\in\N$, there is an infinite $M\subseteq N$
with the following property. If a word of length $1\le l\le r$ occurs
on some $l$-element subset of $M$, then for each $l$-element subset
$D$ of $M$ there is a $t\in\B$ such that $t\cap M=D$ and the word of
$t$ on $D$ is the prescribed word.
\end{enumerate}
In both assertions the sets realizing the conclusion need only be
contained in $N$.
\end{lemma}

\begin{proof}
(i) Identify $\Sigma$ with $\{1,\ldots,k\}$ and extend each
$\lambda^p$ by zero outside $p$. The product closure
$\K=\overline{\{\lambda^p:p\in\B\}}$ has only finite supports by
Section~\ref{initial}, since $\supp\lambda^p=p$ and the alphabet
is discrete. Apply Theorem~\ref{compact} on $N$ in increasing order.
For $p\in\B(M)$ use \eqref{decomp} with $x=\res{\lambda^p}M$
and $A=E$. Agreement on the finite set $p$ is an open condition,
so for some $s,t\in\B$ we have
\[
 \res{\lambda^s}{p}=\res{(x\one_{E\setminus D})}{p},\qquad
 \res{\lambda^t}{p}=\res{(x\one_D)}{p}.
\]
Taking supports gives $p\cap s=E\setminus D$ and $p\cap t=D$.

(ii) Fix a word of length $l\le r$. Colour the $l$-element sets
by whether the word occurs. By Section~\ref{initial} we may pass
to an infinite $L$ on which it occurs everywhere or nowhere.
In the first case choose $t_D\in\B$ realizing it on each $D\in[L]^l$.
The indicators of the $t_D$ have pointwise closure in $c_0$
by Section~\ref{initial}. Apply Lemma~\ref{outside} to the front
$[L]^l$ and $z_D=\res{\one_{t_D}}L$. On the resulting $M$,
\[
 |(t_D\cap M)\setminus D|
 \overset{\text{\eqref{off}}}{\le}\tfrac12
 \quad\Longrightarrow\quad t_D\cap M=D\qquad(D\in[M]^l).
\]
This persists on further subsets. Repeat for the finitely many words.
\end{proof}

We shall use the following elementary estimate for vectors $(v_i)_{i\in H}$
indexed by a finite set $H$,
\begin{equation}\label{fourparts}
 \sup_{|c_i|\le1}\Big\|\sum_{i\in H}c_i v_i\Big\|
 \le4\max_{J\subseteq H}\Big\|\sum_{i\in J}v_i\Big\|.
\end{equation}
Indeed, split the real and imaginary parts into positive and negative
parts. For each resulting family $0\le b_i\le1$ use
$\sum_i b_i v_i=\int_0^1\sum_{b_i\ge t}v_i\,dt$.
For scalars $v_i$ the left side of \eqref{fourparts} is
$\sum_i|v_i|$, by choosing phases.

\begin{proposition}\label{unit}
Let $0<\delta\le1$ and $\varepsilon>0$. Every normalized weakly null
sequence in $X$ admits a basic subsequence $(y_i)$ such that, for
every finitely supported $u=\sum_i a_i y_i$, every $f\in B_{X^*}$
and every $E\subseteq\supp a$,
\begin{equation}\label{joint}
                   |f(P_Eu)|\le(2+\varepsilon)\|u\|
\end{equation}
whenever at least one of the following conditions holds.
\begin{equation}\label{three}
 \begin{aligned}
 &\textup{(i)}\quad |a_i|\ge\delta\|u\|\quad(i\in E),\\
 &\textup{(ii)}\quad |f(y_i)|\ge\delta\quad(i\in E),\\
 &\textup{(iii)}\quad \delta\sum_{i\in E}|a_i|\le |f(P_Eu)|.
 \end{aligned}
\end{equation}
In particular, $K'(\delta)\le2$.
\end{proposition}

\begin{proof}
Let $C=2+\varepsilon$ and take $\rho,\eta>0$ with
\begin{equation}\label{gap}
                   2+8\eta<(1-4\rho)C .
\end{equation}
Pass to a basic subsequence $(x_i)$ with $b<2$. Suppose every
further subsequence fails the assertion. Homogeneity and
Section~\ref{initial} give a front $\B$ of shortest initial segments
supporting witnesses satisfying at least one condition in
\eqref{three}, with
\[
 u_p=\sum_{i\in p}a_i^p x_i,\quad \|u_p\|=1,\quad
 f_p\in B_{X^*},\quad E_p\subseteq\supp a^p,\quad
 W_p=|f_p(P_{E_p}u_p)|>C.
\]
Maximize $|f_p(P_Fu_p)|$ over $F\subseteq E_p$ and replace $E_p$
by a maximizer, updating $W_p$. Conditions (i) and (ii) pass to
subsets. In (iii) the left side decreases or stays fixed while the
right side cannot decrease. Thus
\begin{equation}\label{abs}
 \sum_{i\in E_p}|a_i^p f_p(x_i)|
 \overset{\text{\eqref{fourparts}}}{\le}4W_p .
\end{equation}

Use Lemma~\ref{outside} to secure \eqref{off} on $N$ with
$z_p(i)=|f_p(x_i)|$. By \eqref{coord} we can label each $i\in p$ by
the cell of $(a_i^p,f_p(x_i))$ in a finite partition of
$\{|z|\le4,\ |w|\le1\}$ of diameter at most $\rho\delta$ per cell
in the maximum norm. Apply Lemma~\ref{realize}(i) on $N$.
For $p\in\B(M)$ take $s,t\in\B(N)$ realizing $E_p$ in \eqref{real}.
All three sets lie in $N$, so \eqref{off} applies to each of them.

In (i) approximate $P_{E_p}u_p$ on $p$ by $u_s+u_t$. The error
in each selected coefficient is at most $\rho\delta$ and the
remaining coefficients on $p$ vanish. Hence
\[
 \begin{aligned}
 W_p&\le |f_p(u_s+u_t)|+\rho\delta\sum_{i\in E_p}|f_p(x_i)|
                 +8\sum_{i\in N\setminus p}|f_p(x_i)|\\
 &\overset{\text{\eqref{three}(i), \eqref{off}}}{\le}
 2+\rho\sum_{i\in E_p}|a_i^p f_p(x_i)|+8\eta
 \overset{\text{\eqref{abs}}}{\le}2+4\rho W_p+8\eta .
 \end{aligned}
\]

In (ii) and (iii) approximate the functional values instead.
For each of $s,t$ control the terms outside that set by \eqref{off}.
This gives
\[
 \begin{aligned}
 W_p&\le |(f_s+f_t)(u_p)|+\rho\delta\sum_{i\in E_p}|a_i^p|
        +4\sum_{i\in p\setminus s}|f_s(x_i)|
        +4\sum_{i\in p\setminus t}|f_t(x_i)|\\
 &\overset{\text{\eqref{off}}}{\le}
       2+\rho\delta\sum_{i\in E_p}|a_i^p|+8\eta
       \le 2+4\rho W_p+8\eta .
 \end{aligned}
\]
The final bound uses \eqref{abs} in (ii) and
$\delta\sum_{i\in E_p}|a_i^p|\le W_p$ in (iii).
Thus $(1-4\rho)C<(1-4\rho)W_p\le2+8\eta$, contradicting \eqref{gap}.

For $K'(\delta)$ use a functional norming $P_Eu$ in (i), since
$\|u\|\le1$ gives $|a_i|\ge\delta\ge\delta\|u\|$ on $E$.
\end{proof}

\begin{proof}[Proof of the upper estimate in Theorem~\ref{main}]
We adapt the diagonal argument in the proof of \cite[Proposition~4.2]{dosz}.
Fix $0<\delta\le1$ and $\varepsilon>0$. Start with a basic
subsequence with $b<2$. Choose $0<\kappa<1$ with
$4\kappa+\kappa^2\le\varepsilon$. Apply Proposition~\ref{unit}
on nested subsequences with error $\kappa$ at
$\delta_n=\delta\kappa/((1+\kappa)n)$. Take the $n$th term of
the $n$th subsequence as $y_n$. Each tail $(y_i)_{i\ge n}$
inherits the corresponding estimate by insertion of zeros.

For $u=\sum_i a_i y_i$ on this diagonal sequence with $\|a\|_\infty\le1$
and $E\subseteq\{i:|a_i|\ge\delta\}$, choose
\[
 n=\lfloor\kappa\|u\|\rfloor+1,\qquad
 v=P_{[1,n-1]}u,\qquad w=u-v .
\]
Since the first $n-1$ coefficients have modulus at most one,
\[
 \max\{\|v\|,\|P_Ev\|\}\le n-1\le\kappa\|u\|,\qquad
 \|w\|\le(1+\kappa)\|u\|<\frac{(1+\kappa)n}{\kappa}.
\]
Thus $|a_i|\ge\delta>\delta_n\|w\|$ for $i\in E$, $i\ge n$.
Taking a functional norming $P_Ew$ on the tail now gives
\[
 \|P_Eu\|
 \overset{\text{\eqref{joint}, \eqref{three}(i)}}{\le}
 \kappa\|u\|+(2+\kappa)\|w\|
 \le(2+4\kappa+\kappa^2)\|u\|\le(2+\varepsilon)\|u\| .
 \qedhere
\]
\end{proof}

\subsection{The lower estimate in Theorem~\ref{main}}\label{sharp}

To obtain \eqref{lowerintro} we spread the cancellation in
\cite[Example~8.7]{dosz} over many small coefficients. We first
bound the length of common subsequences of two finite words.

Fix an integer $q\ge4$. For $1\le s<n$, let
\begin{equation}\label{words}
 L_n=q^{q+n},\qquad
 v_{s,n}=\big(1^{q^s}2^{q^s}\cdots q^{q^s}\big)^{L_n/q^{s+1}},
\end{equation}
where powers denote repetition. To compare two words with $s<t<n$,
match a common subsequence. Each constant run of $v_{t,n}$ spans an
interval $I$ of matches in $v_{s,n}$, empty if unmatched.
These intervals are disjoint. A single letter occurs at most
$|I|/q+q^s$ times in $I$, by periodicity. Summing over the $L_n/q^t$
runs bounds the length of the common subsequence by
\begin{equation}\label{lcs}
           \frac{L_n}{q}+\frac{L_n}{q^{t-s}}\le\frac{2L_n}{q}.
\end{equation}

We shall replace a letter $j$ in \eqref{words} by a block of order
$j$ with coefficient $q^{-j}$. The following estimates for the
measures in \eqref{average} will be used in the construction.

\begin{lemma}\label{mass}
Let $D\subseteq\N$ satisfy $b\ge2a$ whenever $a<b$ belong to $D$.
Let $F$ be a block of order $j$ in $D$. For any successive blocks
$G_1<\cdots<G_l$ of order $j$ in $D$,
\begin{equation}\label{column}
                       \sum_{k=1}^l\mu_{G_k}(F)\le2 .
\end{equation}
If $G\subset D$ is a block of order $i>j$, then
\begin{equation}\label{different}
                          \mu_G(F)\le\frac2{\min G}.
\end{equation}
\end{lemma}

\begin{proof}
For \eqref{column} use induction on $j$. At order zero the sum is
at most one. For $j>0$ write $F=\bigcup_{\ell=1}^d F_\ell$,
$d=\min F$, as in \eqref{average}. After the first $G_k$ meeting
$F$, all later blocks start at or beyond $2d$. The children $G_{k,r}$
of those with $\min G_k\ge2d$ form one successive family.
Separating the possible first contribution gives
\[
 \sum_k\mu_{G_k}(F)
 \overset{\text{\eqref{average}}}{\le}
 1+\frac1{2d}\sum_{\ell=1}^d\sum_{\substack{k,r\\\min G_k\ge2d}}
       \mu_{G_{k,r}}(F_\ell)
 \overset{\text{induction}}{\le}1+\frac{2d}{2d}=2.
\]
For $i>j$, expand $\mu_G$ down to order $j$. The first averaging
factor is $1/\min G$ and subsequent factors are at most one. Hence
\[
 \mu_G(F)\le \frac{1}{\min G}\sum_k\mu_{G_k}(F)
        \overset{\text{\eqref{column}}}{\le}\frac{2}{\min G}.\qedhere
\]
\end{proof}

\begin{theorem}\label{lower}
For every integer $q\ge4$ there is an equivalent norm on $c_0$
whose normalized unit vector basis has the following property.
Every subsequence supports a finitely supported vector $u$ and a nonempty proper subset
$E$ of its support with
\begin{equation}\label{witness}
 \begin{gathered}
 \|u\|_\infty=1,\qquad \|u\|\le1+4/q,\qquad \|P_Eu\|\ge2,\\
 \min_{i\in E}|u(i)|=q^{-q}>q^{-q-2}=|u(j)|
 \quad(j\in\supp u\setminus E).
 \end{gathered}
\end{equation}
In particular, \eqref{lowerintro} holds and $E$ is greedy for $u$.
\end{theorem}

\begin{proof}
\emph{The norm and the test vectors.}
Use $L_n,v_{s,n}$ from \eqref{words}. Put $\alpha=q^{-q-2}$
and $R=q^{q+4}$. Fix an injection $\sigma$ from the nonempty finite
subsets of $\N$ into the positive even integers. Choose an infinite
$D\subseteq\{2,3,\ldots\}$ recursively so that for $a<b$ in $D$,
\begin{equation}\label{sparse}
 b>2RL_a,\qquad b>\max_{\varnothing\ne A\subseteq[1,a]}\sigma(A).
\end{equation}
Identify $c_0(D)$ with $c_0$ by the increasing enumeration of $D$,
keeping the original indices in \eqref{average}. In particular,
\eqref{sparse} implies $b\ge2a$ for $a<b$ in $D$. A choice $p$ consists of
\[
  B_1<\cdots<B_R<n<F_1<\cdots<F_{L_n},\qquad
  A=\bigcup_{r=1}^R B_r,\qquad s=\sigma(A).
\]
All blocks are in $D$, $n\in D$, the $B_r$ have order $q+1$ and
the orders $(j_l)$ of the $F_l$ form $v_{s,n}$. Taking $a=\max A$
and $b=n$ in \eqref{sparse} gives $s<n$. Every infinite subset of $D$
supports such a choice. Take $R$ consecutive blocks of order $q+1$,
then the next index $n$ and finally the prescribed $L_n$ blocks
by \eqref{average}.
The positive part $z_p$ will give the large projection, while the
small coefficients on $A$ will cancel one unit in $f_p(u_p)$. Set
\begin{align*}
 z_p&=e_n+\sum_{l=1}^{L_n}q^{-j_l}\one_{F_l},
 & u_p&=z_p-\alpha\one_A,\\
 g_p&=e_n^*+L_n^{-1}\sum_{l=1}^{L_n}q^{j_l}\mu_{F_l},
 & h_p&=(\alpha R)^{-1}\sum_{r=1}^R\mu_{B_r}.
\end{align*}
For $f_p=g_p+h_p$ define
\[
 \|x\|=\max\{\|x\|_\infty,\sup_p|f_p(x)|\}.
\]
Since the blocks are disjoint and $(\alpha R)^{-1}=q^{-2}$,
\[
 \|f_p\|_1\le 1+q^q+\alpha^{-1},\qquad
 0\le f_p(e_i)\le\max\{1,q^q/L_n,q^{-2}\}=1 .
\]
Thus the norm is equivalent to $\|\cdot\|_\infty$, and the unit
vectors remain normalized and weakly null. On $E=\supp z_p$
the coefficients meet \eqref{witness}, and
\begin{equation}\label{positive}
 \|P_Eu_p\|\ge f_p(z_p)
 =1+\frac1{L_n}\sum_{l=1}^{L_n}q^{j_l}q^{-j_l}=2.
\end{equation}

\smallskip
\emph{Estimates for a second functional.}
Write $A',s',m,B'_r,G_k,i_k$ for the data of a choice $t$.
All evaluations below are real even over $\mathbb C$, since $u_p$
has real coordinates and $f_t$ has nonnegative coefficients. Thus
\begin{equation}\label{signedestimate}
 -1-\alpha(1+q^q)\le-\alpha\|f_t\|_1\le f_t(u_p)
                                  \le g_t(z_p)+h_t(u_p).
\end{equation}
If $m\le n$, then $h_t(z_p)=0$ and $h_t(u_p)\le0$.
If also $s'=s$, injectivity gives $A'=A$, so $h_t(u_p)=-1$.
For $m>n$, at most one $B'_r$
starting at or before $n$ meets $[n,\infty)$, contributing at most
$q^{-2}$. Each later block satisfies
\[
 \alpha^{-1}\mu_{B'_r}(z_p)
 \overset{\text{\eqref{different}}}{\le}
 \frac{2L_n}{\alpha\min B'_r}
 \overset{\text{\eqref{sparse}}}{<}q^{-2}.
\]
Averaging gives $h_t(u_p)\le h_t(z_p)\le2q^{-2}$.

In $g_t(z_p)$, at most one $G_k$ starting at or before $n$
contributes, by at most $q^q/L_m\le q^{-2}$. For $\min G_k>n$,
separate the orders in
\[
 q^{i_k}\mu_{G_k}(z_p)=\sum_l q^{i_k-j_l}\mu_{G_k}(F_l).
\]
The terms with $j_l>i_k$ sum to at most $1/q$ by disjointness.
For the smaller orders,
\begin{equation}\label{cross}
 \sum_{j_l<i_k}q^{i_k-j_l}\mu_{G_k}(F_l)
 \overset{\text{\eqref{different}}}{\le}
 \frac{2q^{q-1}L_n}{\min G_k}\overset{\text{\eqref{sparse}}}{<}q^{-2}.
\end{equation}

\smallskip
\emph{Equal orders.}
For the remaining terms form the matrix
\[
 \left(\mu_{G_k}(F_l)\,\one_{\{\min G_k>n,\ i_k=j_l\}}\right)_{k,l}
 \quad\text{and put}\quad
 S=\frac1{L_m}\sum_{\min G_k>n}\sum_{j_l=i_k}\mu_{G_k}(F_l).
\]
The row sums are at most one by disjointness and the column sums
at most two by \eqref{column}. Together with the preceding estimates
this gives
\begin{equation}\label{rowcol}
 g_t(z_p)\overset{\text{\eqref{cross}}}{\le} z_p(m)+S+1/q+2/q^2,
 \qquad S\le\min\{1,2L_n/L_m\}.
\end{equation}
An improvement is needed only for $m=n$, $s'\ne s$.
Label each positive entry by the length of a longest chain ending
there with both indices strictly increasing. Such a chain gives a
common subsequence of $v_{s',n}$ and $v_{s,n}$. As $s,s'$ are distinct
even integers, the number of labels is at most
\[
 \frac{L_n}{q}+\frac{L_n}{q^{|s'-s|}}
 \le L_n(q^{-1}+q^{-2})
\]
by the first bound in \eqref{lcs}.

The successive blocks prevent crossings,
\[
 k<k',\quad G_k\cap F_l\ne\varnothing,\quad
 G_{k'}\cap F_{l'}\ne\varnothing
 \quad\Longrightarrow\quad l\le l'.
\]
Therefore entries of a given label pairwise share a row or column.
If two have different columns, they and every other entry with that
label must lie in the same row. Otherwise they all lie in one column.
Each label contributes at most two, so
\begin{equation}\label{sameanchor}
 S\overset{\text{\eqref{column}, \eqref{lcs}}}{\le}
 \frac{2}{L_n}\,L_n\left(\frac1q+\frac1{q^2}\right)
 =\frac2q+\frac2{q^2}.
\end{equation}

Substituting \eqref{rowcol} and \eqref{sameanchor} into
\eqref{signedestimate} gives the following upper bounds.
For $m>n$ in $D$, \eqref{sparse} gives $m\ge 2n\ge n+2$, so
$L_n/L_m=q^{n-m}\le q^{-2}$.
\[
\begin{array}{c|ccc}
 &z_p(m)&S&h_t(u_p)\\ \hline
 m<n&0&1&0\\
 m>n&1/q&2/q^2&2/q^2\\
 m=n,\ s'=s&1&1&-1\\
 m=n,\ s'\ne s&1&2/q+2/q^2&0
\end{array}
\]
In every row, since $q\ge4$,
\[
 f_t(u_p)
 \overset{\text{\eqref{rowcol}}}{\le}z_p(m)+S+h_t(u_p)+1/q+2/q^2
 \le1+3/q+4/q^2\le1+4/q .
\]
The left side of \eqref{signedestimate} is at least $-1-4/q$.
Hence $\|u_p\|\le1+4/q$. Every subsequence supports such a choice,
so \eqref{witness} gives $K(q^{-q})\ge2/(1+4/q)$.
\end{proof}

\begin{proof}[Conclusion of Theorem~\ref{main}]
Since $K(\delta)$ is nonincreasing in $\delta$, the upper bound
and \eqref{lowerintro} give
\[
 2=\lim_{q\to\infty}\frac{2}{1+4/q}
    \overset{\text{\eqref{lowerintro}}}{\le}\lim_{\delta\downarrow0}K(\delta)
    =\sup_{0<\delta\le1}K(\delta)\le2.\qedhere
\]
\end{proof}

\begin{remark}[A one-sided rate of convergence]
For $T=\log(1/\delta)$ sufficiently large, set
$q=\lfloor T/\log T\rfloor$. Then $q\ge4$ and $q\log q\le T$, so
$\delta\le q^{-q}$. Monotonicity gives the one-sided estimate
\begin{equation}\label{speed}
 0\le 2-K(\delta)\le 2-K(q^{-q})
 \overset{\text{\eqref{lowerintro}}}{\le}\frac8{q+4}
 \le8\,\frac{\log\log(1/\delta)}{\log(1/\delta)} .
\end{equation}
\end{remark}

\begin{remark}[Sharpness of Theorem~\ref{compact}]\label{sharpcompact}
\emph{The size of the second piece.}
We adapt the two-colour example in \cite[second remark after Theorem~7.3]{dosz}.
Fix $r\ge1$. On a finite support in increasing order place the word
\begin{equation}\label{binary}
 1\,(2^r1^r)^{r-1}2^r\,
 1^{rs}2^{r(n_1-s)}\cdots 1^{rs}2^{r(n_r-s)} .
\end{equation}
Here $s$ is the first index and $n_j$ starts the $j$th prefix run
$2^r$. Set all other coordinates to zero and take the pointwise
closure. An infinite support in the closure would fix all prefix
indices along a convergent sequence, hence the total length,
a contradiction.

Place such a word in any infinite $M$ and put $A=\supp x\setminus\{s\}$
for its restriction $x$. If $|D|<r$ and
$x\one_{A\setminus D}\in\res{\K}{M}$, some original word agrees
with it on $\supp x$. Its parameters $s',n'_j$ satisfy $s'\ne s$
because it vanishes at $s$.

Each of the $4r-1$ runs following the initial $1$ has length at
least $r$ and survives. Starting with $2$, the surviving word must
therefore use all $4r-1$ corresponding runs in order. One of the
$r$ prefix runs $2^r$ loses no index and fills its counterpart, so
$n'_j=n_j$ for some $j$. Comparing the two later runs indexed by
this $j$ gives
\[
 rs'\ge rs-(r-1),\qquad r(n_j-s')\ge r(n_j-s)-(r-1)
 \quad\Longrightarrow\quad |s'-s|<1 .
\]
This contradicts $s'\ne s$, so $h\ge r$ even for $k=2$.

\smallskip
\emph{The weighted estimate.}
Use two extra nonzero symbols $\star,\diamond$ distinct from
$1,\ldots,q$. For $s<n<F$ with $|F|=L_n$, put $\star$ at $s$,
$\diamond$ at $n$ and the word $v_{s,n}$ of \eqref{words} on $F$.
Put zeros elsewhere and take the pointwise closure. Again all
supports are finite, since the first two indices fix the length.

Choose the indices in an arbitrary infinite $M$. For the resulting
restriction $x$ put $A=\{n\}\cup F$, $w_n=1/2$ and
$w_i=1/(2L_n)$ on $F$. Suppose $B\subseteq A$ and
$x\one_B\in\res{\K}{M}$, where $\K$ denotes this closure.
If $n\notin B$, the retained weight is at most $1/2$.
Otherwise an original sequence agreeing on $\supp x$ has the same
index $n$ and a first index $s'\ne s$. The letters on $B\cap F$
form a common subsequence of $v_{s,n}$ and $v_{s',n}$. Hence
\[
 \sum_{i\in B}w_i=\frac12+\frac{|B\cap F|}{2L_n}
 \overset{\text{\eqref{lcs}}}{\le}\frac12+\frac1q .
\]
Since $\sum_{i\in A}w_i=1$, letting $q\to\infty$ proves sharpness
in \eqref{halftrace} when the alphabet size is allowed to vary.
\end{remark}

\subsection{Projections with a fixed initial segment}

For Proposition~\ref{unit} we needed only the two pieces in
\eqref{decomp}. The bound $|D|\le h$ will now give a common estimate
for greedy projections and projections of bounded oscillation.
The parameter $\beta$ indicates whether the initial segment is
retained ($\beta=1$) or omitted ($\beta=0$).

\begin{lemma}\label{fixed}
Let $0<6\eta<\zeta\le1$, $d>0$ and $\beta\in\{0,1\}$. Let $(x_i)$
be a normalized weakly null basic sequence with $b<1+\eta$.
Let $H$ be finite, $N$ infinite, $H<N$, and $\B$ a front on $N$.
For each $p\in\B$ suppose we are given
\begin{equation}\label{badhead}
 \begin{gathered}
 u_p=v_p+\sum_{i\in p}a_i^p x_i,\qquad
 v_p\in\operatorname{span}\{x_i:i\in H\},\qquad \|u_p\|=1,\\
 F_p\subseteq\{i\in p:|a_i^p|\ge d\},\qquad
 W_p=\|\beta v_p+P_{F_p}u_p\|>2+\zeta .
 \end{gathered}
\end{equation}
Choose $f_p\in B_{X^*}$ with
$f_p(\beta v_p+P_{F_p}u_p)=W_p$.
Then there are an infinite $M\subseteq N$ and $h\in\N$ such that
\eqref{off} holds on $M$ for $z_p(i)=|f_p(x_i)|$ and each
$p\in\B(M)$ admits $D_p\subseteq F_p$ with
\begin{equation}\label{qpart}
 |D_p|\le h,\qquad
 \re f_p(P_{D_p}u_p)>\beta+\zeta-6\eta .
\end{equation}
Moreover, with $B_d=36/d$, for each $r\in\N$ and each infinite
$L\subseteq M$ there is an infinite $L'\subseteq L$ such that
\begin{equation}\label{qsmall}
 \Big\|\sum_{i\in A}c_i x_i\Big\|
       \le B_d\max_{i\in A}|c_i|
 \quad\big(A\subseteq L',\ 1\le |A|\le r\big)
\end{equation}
for all scalars $(c_i)_{i\in A}$.
\end{lemma}

\begin{proof}
Apply Proposition~\ref{unit} under \eqref{three}(i) on $N$ with
threshold $\min\{1,d/3\}$ and bound $3$. Restrict $N$ and $\B$ to
the resulting subsequence, retaining the same notation. For
$p\in\B$, $\|v_p\|\le b<2$ and $\|u_p-v_p\|<3$, so
\[
 \max_{A\subseteq F_p}\|P_Au_p\|\le3\|u_p-v_p\|\le9 .
\]
For $|c_i|\le1$ we have $|dc_i/a_i^p|\le1$ on $F_p$. Thus
\begin{equation}\label{qm}
 \Big\|\sum_{i\in F_p}c_i x_i\Big\|
 \overset{\text{\eqref{fourparts}}}{\le}
 \frac4d\max_{A\subseteq F_p}\|P_Au_p\|\le B_d .
\end{equation}

Apply Lemma~\ref{outside} with $z_p(i)=|f_p(x_i)|$.
Since the $v_p$ lie in a bounded subset of a fixed finite-dimensional
space, a finite colouring by cells of diameter $\eta$ gives a further
$N'$ with $\|v_p-v_t\|\le\eta$ for $p,t\in\B(N')$.
Label each $i\in p$ by the cell of $a_i^p$ in a finite partition
of $\{|z|\le4\}$ of mesh at most $\eta/B_d$.

Suppose $p,t\in\B(N')$ have matching labels on $p\cap t\subseteq F_p$.
For $D=F_p\setminus t$, compare the part left after removing $D$
with $u_t$. Since $\|\beta v_p-v_t\|\le1-\beta+\eta$,
\begin{equation}\label{onepiece}
\begin{aligned}
 W_p-\re f_p(P_Du_p)
 &\le \re f_p(u_t)+\|\beta v_p-v_t\|\\
 &\quad+\Big\|\sum_{i\in p\cap t}(a_i^p-a_i^t)x_i\Big\|
       +\sum_{i\in t\setminus p}|a_i^t f_p(x_i)|\\
 &\overset{\text{\eqref{coord}, \eqref{qm}, \eqref{off}}}{\le}
       1+(1-\beta+\eta)+\eta+4\eta=2-\beta+6\eta .
\end{aligned}
\end{equation}
Apply Lemma~\ref{realize}(i) to $\B(N')$. For $p\in\B(M)$ in the
resulting set $M$, take $t$ to be the first realizing set for $E=F_p$.
The second meets $p$ in $D$, so $|D|\le h$.
By \eqref{badhead} and \eqref{onepiece}, $D_p=D$ satisfies
\eqref{qpart}. In particular $D_p\ne\varnothing$, since $\zeta>6\eta$.

To obtain \eqref{qsmall}, observe that $|F_p|$ is unbounded on every
$\B(L)$, $L\in[M]^\omega$. Otherwise use its bound as $r$ in
Lemma~\ref{realize}(ii) on $L$. For $p$ inside the resulting set
the nonempty word on $F_p$ can be realized by a single $t\in\B(L)$
with $p\cap t=F_p$. Now $D=\varnothing$ in \eqref{onepiece}, giving
\[
 2+\zeta<W_p\le2-\beta+6\eta\le2+6\eta ,
\]
a contradiction.

Colour $[L]^r$ by whether \eqref{qsmall} holds for all scalars and
take a homogeneous $L'$ by Section~\ref{initial}. Some $p\in\B(L')$
has $|F_p|\ge r$. On any $r$-element subset of $F_p$, \eqref{qm}
implies \eqref{qsmall} by scaling and inserting zeros. Hence the
estimate holds on $[L']^r$ and, by padding with zeros, on smaller sets.
\end{proof}

\subsection{Quasi-greedy subsequences}
We answer both parts of Question~\ref{qgreedy}.
For a normalized weakly null sequence generating a spreading model
inequivalent to the $c_0$ basis, \cite[Theorem~3.4, p.~16]{aa} gives
a quasi-greedy subsequence with constant $1+\varepsilon$ for every
$\varepsilon>0$. See also Causey and Dilworth \cite{cd}.

\begin{corollary}\label{quasi}
For every $\varepsilon>0$, every normalized weakly null sequence
has a basic subsequence with quasi-greedy projection constant at most
$2+\varepsilon$. No bound below $2$ works uniformly, so $Q=2$ in \eqref{qdef}.
In particular, every infinite-dimensional Banach space contains
a normalized quasi-greedy basic sequence.
\end{corollary}

\begin{proof}
The strict gap in \eqref{witness} makes $E$ greedy. Hence
$Q\ge\sup_{q\ge4}2/(1+4/q)=2$.

\smallskip
\emph{Reduction to a projection retaining the initial segment.}
Fix $0<\varepsilon\le1$ and put $d_n=\varepsilon/(n+1)$ for $n\ge0$.
We claim that some basic subsequence $(y_i)$ satisfies
\begin{equation}\label{retain}
 \|P_{[1,n]}u+P_Fu\|\le(2+\varepsilon)\|u\|
 \qquad\big(F\subseteq\{i>n:|a_i|\ge d_n\|u\|\}\big)
\end{equation}
for every $n\ge0$, every finitely supported $u=\sum_i a_i y_i$
and every finite $F$ as indicated.

Indeed, once \eqref{retain} holds, take a unit vector $u$ and
a greedy set $E$. If $t=\min_{i\in E}|a_i|=0$, then $P_Eu=u$.
Otherwise $n=\lceil\varepsilon/t\rceil-1$ gives $d_n\le t$ and
$nt<\varepsilon$. Greediness bounds every omitted coefficient by
$t$, so
\[
 \|P_Eu\|\le\|P_{[1,n]}u+P_{E\cap(n,\infty)}u\|
          +\sum_{\substack{i\le n\\i\notin E}}|a_i|
 \overset{\text{\eqref{retain}}}{\le}2+\varepsilon+nt<2+2\varepsilon .
\]
For a convergent expansion apply the homogeneous estimate to
truncations beyond $\max E$, which preserve greediness, and pass
to the limit. Using $\varepsilon/2$ in place of $\varepsilon$ gives the claimed
subsequence and hence $Q\le2$.

\smallskip
\emph{Proof of \eqref{retain}.}
Suppose it fails on every subsequence. Put $\eta=\varepsilon/100$
and choose $(x_i)$ with $b<1+\eta$. Inside any infinite index set
there must be $H<N$ and a front on $N$ satisfying \eqref{badhead}
with
\[
           \beta=1,\qquad \zeta=\varepsilon,\qquad d=d_{|H|}.
\]
Otherwise, starting with $H=\varnothing$, thin the remaining tail
so that no finite subset admits \eqref{badhead} for the current $H$.
This is possible because witnesses in every infinite subset would
give a front of shortest initial segments. Append the first point
of the new tail to $H$ and repeat. At each $|H|=n$ the eventual
tail avoids those witnesses, giving \eqref{retain} by homogeneity.

Apply Lemma~\ref{fixed} once to obtain $N_0$ and fix $B=B_d$ from
this application. Thus \eqref{qsmall} is available after thinning
any infinite subset of $N_0$ for any prescribed $r$, with the
same $B$. Use one finite partition of $\{|z|\le4\}$ of mesh
at most $\eta/B$ throughout.

Inside $N_{j-1}$ choose $H_j<T_j$ and a front $\B_j$ as above.
Lemma~\ref{fixed} gives $M_j\subseteq T_j$ and $h_j$ such that
for $p\in\B_j(M_j)$,
\begin{equation}\label{qbig}
 \begin{gathered}
 \sum_{i\in M_j\setminus p}|f_p(x_i)|\le\eta,\qquad
 |D_p|\le h_j,\qquad \re f_p(P_{D_p}u_p)>1+\varepsilon-6\eta .
 \end{gathered}
\end{equation}
Use \eqref{qsmall} from the first application with $B$ and $r=h_j$
to thin $M_j$. For $p$ in the restricted front, record on $D_p$
the word of cells in the fixed partition of mesh $\eta/B$.
Its length is at most $h_j$. By Section~\ref{initial} thin further to $L_j$ on which this
word is constant, say $w_j$.

Apply Lemma~\ref{realize}(ii) to the labels of \emph{all} coefficients
on $\B_j(L_j)$ with $r=h_j$, obtaining $N_j$. Thus
\[
 H_j<N_j,\quad H_j\cup L_j\subseteq N_{j-1},\quad
 N_j\subseteq L_j\subseteq M_j .
\]
Each nonempty subword of $w_j$ occurs in $N_j$ by restricting
$D_p$ for any $p\in\B_j(N_j)$. Hence it can be realized on any
subset of $N_j$ of the appropriate size.

By Lemma~\ref{wqo} for finite words, $w_j$ is a subsequence of $w_k$
for some $j<k$. Choose $p\in\B_j(N_k)$. Since $D_p\subseteq N_k$
and $|D_p|=|w_j|\le|w_k|\le h_k$, realize $w_j$ on $D_p$
at stage $k$ by $t\in\B_k(L_k)$, so
\begin{equation}\label{crossword}
        t\cap N_k=D_p,\qquad
        |a_i^t-a_i^p|\le\eta/B\quad(i\in D_p).
\end{equation}
Since $H_k<N_k$ and $H_k\cup L_k\subseteq N_j$, we have
\[
 p\cap t=D_p,\qquad H_k\cup(t\setminus p)\subseteq M_j\setminus p.
\]
The error on $D_p$ is at most $B(\eta/B)=\eta$ by \eqref{qsmall}
at stage $j$. All other coefficients of $u_t$, including those in
its initial segment, are controlled by \eqref{qbig} at stage $j$.
Consequently
\[
 \begin{aligned}
 1&\ge\re f_p(u_t)\\
  &\overset{\text{\eqref{coord}, \eqref{crossword}}}{\ge}
    \re f_p(P_{D_p}u_p)-\eta-4\sum_{i\in M_j\setminus p}|f_p(x_i)|\\
  &\overset{\text{\eqref{qbig}}}{>}1+\varepsilon-11\eta>1 ,
 \end{aligned}
\]
a contradiction. This proves \eqref{retain}.

If $X$ contains $\ell_1$, normalize the image of its unconditional
basis. Otherwise choose each unit vector in the common kernel of
norming functionals for its predecessors. The distances are at least
one, and the $\ell_1$ alternative in \cite[Theorem~1.0, p.~707]{ros} is
excluded. Take a weakly Cauchy subsequence $(z_i)$ and apply the
first assertion to its normalized differences, which are weakly null by
\[
 \frac{|f(z_{2i})-f(z_{2i-1})|}{\|z_{2i}-z_{2i-1}\|}
 \le |f(z_{2i})-f(z_{2i-1})|\longrightarrow0\qquad(f\in X^*).
 \qedhere
\]
\end{proof}

\subsection{Sequences equivalent to the unit vector basis of \texorpdfstring{$c_0$}{c0}}
We deduce the answer to Question~\ref{qzero} directly from Theorem~\ref{main}.

\begin{corollary}\label{c0}
For every $\varepsilon>0$, each sequence equivalent to the unit
vector basis of $c_0$ has a $(2+\varepsilon)$-suppression unconditional
subsequence. No constant less than $2$ works for all such sequences.
\end{corollary}
\begin{proof}
Normalization preserves the projections and \eqref{c0bounds}
with possibly different bounds $A,B$, since the original norms
are bounded above and away from zero. The sequence is weakly null
by \eqref{weakc}. Choose $0<\delta\le1$ with $B\delta\le A\varepsilon/2$.
Apply Theorem~\ref{main} with error $\varepsilon/2$ and scale $u$
so that $\|a\|_\infty=1$. For $F=\{i\in E:|a_i|\ge\delta\}$,
\[
 \begin{aligned}
 \|P_Eu\|&\le\|P_Fu\|+\|P_{E\setminus F}u\|\\
 &\overset{\text{\eqref{elton}, \eqref{c0bounds}}}{\le}
 (2+\varepsilon/2)\|u\|+B\delta
 \overset{\text{\eqref{c0bounds}}}{\le}(2+\varepsilon)\|u\|.
 \end{aligned}
\]
Homogeneity and density finish the upper estimate.
Conversely, Theorem~\ref{lower} forces every uniform bound
to be at least $\sup_{q\ge4}2/(1+4/q)=2$.
\end{proof}

\section{Further applications}\label{consequences}

\subsection{The eight constants}
We follow the real definitions in \cite[Sections~4--7]{dosz}
and the same inequalities with complex scalars.
Throughout, $0<\delta\le1$. Each constant is
the infimum of the bounds $M$ valid on a basic subsequence of every
normalized weakly null sequence in the indicated class.

Define $L(\delta)$ and $L'(\delta)$ as $K(\delta)$ and $K'(\delta)$,
respectively, with the same normalizations, but require
$|a_i|\ge\delta$ for all $i\in\supp a$ and allow every finite $E$
\cite[Definition~4.1]{dosz}. For $C(\delta)$ require
$M$-suppression unconditionality for sequences satisfying
\eqref{c0bounds} with $B/A\le1/\delta$
\cite[Section~5, before Theorem~5.2]{dosz}.

For $A(\delta)$ require \eqref{projdef} whenever
\begin{equation}\label{convexdef}
              \delta\sum_{i\in E}|a_i|\le\|P_Eu\|.
\end{equation}
The projection inequality and the associated subsequence constant
appear in \cite[Section~6, before Theorems~6.1 and~6.2]{dosz},
respectively. The original notion of convex unconditionality
is due to Argyros, Mercourakis and Tsarpalias \cite{amt}.

For the last two constants let $S$ range over compact Hausdorff
spaces and put $u=\sum_i a_i f_i$ on the selected subsequence
in $C(S,\F)$ \cite[Section~7, before Theorem~7.5]{dosz}.
For $K^*(\delta)$ require
\begin{equation}\label{starpoint}
 \left|\sum_{i\in E}a_i f_i(t)\right|\le M\|u\|_\infty
 \qquad(t\in S,\ E\subseteq\{i:|f_i(t)|\ge\delta\}).
\end{equation}
For $L^*(\delta)$ require $M$-suppression unconditionality when
the original functions take only values of modulus zero or at least
$\delta$.

\begin{corollary}\label{eight}
Over either scalar field, with suprema over $0<\delta\le1$,
\begin{equation}\label{eightvalues}
\begin{aligned}
 \sup_\delta K(\delta)&=\sup_\delta K'(\delta)
 =\sup_\delta K^*(\delta)=\sup_\delta A(\delta)\\
 &=\sup_\delta L(\delta)=\sup_\delta L'(\delta)
 =\sup_\delta L^*(\delta)=\sup_\delta C(\delta)=2 .
\end{aligned}
\end{equation}
\end{corollary}

\begin{proof}
Theorem~\ref{main} gives $\sup_\delta K(\delta)=2$.
Every normalized sequence equivalent to the $c_0$ basis satisfies
\eqref{c0bounds} for some $B/A<\infty$, hence belongs to the class
for $C(A/B)$. Thus Corollary~\ref{c0} and the normalized examples
in Theorem~\ref{lower} give $\sup_\delta C(\delta)=2$.

For the other upper bounds delete zero coefficients from $E$.
Use a functional norming $P_Eu$ in \eqref{three}(i),(iii) and
point evaluation in \eqref{three}(ii). For $L^*$ apply \eqref{starpoint}
to $\{i\in E:f_i(t)\ne0\}$ and take the supremum over $t$. Thus
\[
 L\le K\le2,\qquad L'\le K'\le2,\qquad
 L^*\le K^*\le2,\qquad A\le2
\]
at every threshold, over either field.

Over $\mathbb R$, \cite[Theorem~5.2]{dosz} identifies
$\sup_\delta L(\delta)$ and $\sup_\delta L'(\delta)$ with
$\sup_\delta C(\delta)$, which we have just shown to be $2$.
Apply \cite[Theorems~7.5 and~6.2(ii)]{dosz} at the indicated
thresholds, using the pointwise argument above for the middle inequality.
\[
 L'(\delta)\overset{\text{Thm.~7.5}}{\le} L^*(\delta/2)
 \le K^*(\delta/2)\overset{\text{Thm.~7.5}}{\le}K'(\delta/2)
 \overset{\text{Thm.~6.2(ii)}}{\le} A(\delta/4).
\]
Taking suprema proves the real lower bounds.

To transfer them, embed each real $X$ in $\ell_\infty(B_{X^*},\mathbb C)$
by $Jx(f)=f(x)$. For real $a_i$, Hahn--Banach gives
\[
 \Big\|\sum_i a_i Jx_i\Big\|_\infty
 =\sup_{f\in B_{X^*}}\Big|f\Big(\sum_i a_i x_i\Big)\Big|
 =\Big\|\sum_i a_i x_i\Big\|.
\]
Weak nullity passes to $Jx_i$ since the real and imaginary parts
of each functional composed with $J$ lie in $X^*$. The partial sums
on a complex basic subsequence restrict to the real closed span.
Testing real coefficients therefore gives the real estimates for
$K',L,L',A$. For $K^*,L^*$ use the natural
inclusion $C(S,\mathbb R)\subset C(S,\mathbb C)$, which also preserves
point values. Thus each complex supremum is at least its real counterpart.
\end{proof}

\subsection{A uniform version of Rosenthal's theorem}
Rosenthal's theorem for indicator functions is recalled in
\cite[Theorem~7.1]{dosz}. The following gives a bound independent
of the gap in \cite[Theorem~7.3]{dosz}.

\begin{corollary}\label{rosenthal}
Let $S$ be compact Hausdorff and let $(f_i)$ be a normalized weakly
null sequence in $C(S,\F)$ such that
\[
       \inf\{|f_i(t)|:i\in\N,\ t\in S,\ f_i(t)\ne0\}>0 .
\]
For every $\varepsilon>0$ there is a $(2+\varepsilon)$-suppression
unconditional subsequence. No smaller uniform bound than $2$ is possible.
\end{corollary}
\begin{proof}
For fixed $\delta$, the sequences with gap at least $\delta$
are precisely those defining $L^*(\delta)$.
The infimum of uniform bounds is therefore
$\sup_{0<\delta\le1}L^*(\delta)\overset{\text{\eqref{eightvalues}}}{=}2$.
\end{proof}

\subsection{Unconditionality on \texorpdfstring{$\ell_1$}{l1} subsets}
For normalized $(y_i)$ and finite nonempty $E$, $D$-equivalence
to the $\ell_1$ basis in \cite[Section~1, before Theorem~1.4]{dosz}
amounts to
\begin{equation}\label{ellone}
 \frac1D\sum_{i\in E}|b_i|\le\Big\|\sum_{i\in E}b_i y_i\Big\|
 \le\sum_{i\in E}|b_i|\qquad\text{for all scalars }(b_i).
\end{equation}
Indeed, for any lower and upper bounds $A,B$ with $B/A\le D$,
a singleton gives $B\ge1$, hence $A\ge1/D$. The upper estimate
is the triangle inequality. The next result removes the dependence on $D$ in
\cite[Theorem~1.4]{dosz}.

\begin{corollary}\label{ellcor}
For every $D\ge1$ and $\varepsilon>0$, each normalized weakly null
sequence admits a basic subsequence $(y_i)$ such that
\[
 \Big\|\sum_{i\in E}a_i y_i\Big\|
 \le(2+\varepsilon)\Big\|\sum_i a_i y_i\Big\|
\]
whenever \eqref{ellone} holds. The infimum of the bounds uniform
in $D$ is $2$.
\end{corollary}
\begin{proof}
For the upper bound select a subsequence for $A(1/D)$ with
constant $2+\varepsilon$ by \eqref{eightvalues}. On this subsequence
\[
 D^{-1}\sum_{i\in E}|a_i|
 \overset{\text{\eqref{ellone}}}{\le}\|P_Eu\|
 \quad\overset{\text{\eqref{convexdef}}}{\Longrightarrow}\quad
 \|P_Eu\|\le(2+\varepsilon)\|u\|.
\]

Conversely, suppose $C$ works for every $D$. For a fixed gap
$\delta$, choose a $3$-suppression unconditional subsequence
$(g_i)$ by Corollary~\ref{rosenthal}. For $t\in S$ and finite
$H\subseteq\{i:g_i(t)\ne0\}$,
\[
 \delta\sum_{i\in H}|b_i|
 \le\sum_{i\in H}|b_i g_i(t)|
 \overset{\text{\eqref{fourparts}}}{\le}
 4\max_{J\subseteq H}\Big\|\sum_{i\in J}b_i g_i\Big\|_\infty
 \le12\Big\|\sum_{i\in H}b_i g_i\Big\|_\infty .
\]
Thus every nonempty such $H$ satisfies \eqref{ellone} with
$D=12/\delta$. Pass to a further subsequence for this $D$, still
denoted by $(g_i)$. For $H=\{i\in E:g_i(t)\ne0\}$ this gives
\[
 |(P_Eu)(t)|=|(P_Hu)(t)|\le\|P_Hu\|_\infty\le C\|u\|_\infty .
\]
This also holds for $H=\varnothing$. Taking the supremum over $t$
gives $L^*(\delta)\le C$ for every
$\delta$, so $C\ge2$ by \eqref{eightvalues}.
\end{proof}

\subsection{Projections of bounded oscillation}
Following \cite[Section~2, before Theorem~2.1]{dosz}, for
a finite set $E$ meeting the support of $a$ put
\[
 \osc(a,E)=\frac{\max_{i\in E}|a_i|}{\min_{i\in E,\ a_i\ne0}|a_i|}.
\]
When $E$ misses the support, we set $\osc(a,E)=1$.
Dilworth, Odell, Schlumprecht and Zs\'ak \cite[Theorem~2.1]{dosz}
obtain a bound under a Schreier decomposition condition on $E$.
Over $\mathbb R$, \cite[Corollary~2.7, p.~10]{aab} gives a single
subsequence with $\Phi(t)\le C(1-\log t)$. To apply it, discard
zero coefficients from $E$, use one block and set $t=1/D$.
In the notation of \cite[pp.~3--4]{aab} the resulting bound is
$\beta(D,D)=\Phi(1/D)\le C(1+\log D)$. Here we fix $D$ before
choosing the subsequence.

\begin{theorem}\label{osc}
For every $D\ge1$ and $\varepsilon>0$, every normalized weakly null
sequence admits a basic subsequence $(y_i)$ such that
\begin{equation}\label{oscgoal}
 \Big\|\sum_{i\in E}a_i y_i\Big\|
 \le(2+\varepsilon)\Big\|\sum_i a_i y_i\Big\|
 \qquad\text{whenever }\operatorname{osc}(a,E)\le D
\end{equation}
for all finitely supported $(a_i)$ and all finite $E\subset\N$.
No $C<2$ works uniformly in $D$.
\end{theorem}

There is no restriction on the coefficients outside $E$ or on the
decomposition of $E$. The subsequence may depend on $D$ and
$\varepsilon$. A uniform bound for all $D$ on one subsequence
would imply suppression unconditionality.

\begin{proof}
Fix $D\ge1$ and $0<\varepsilon\le1$. Put $\eta=\varepsilon/100$.
Suppose \eqref{oscgoal} fails on every subsequence and pass to a
basic subsequence $(x_i)$ with basis constant $b<1+\eta$.

We claim that for every $0<s\le1$, inside any infinite index set
there are $H<N$, a front on $N$ and $0<d\le s$ for which
\eqref{badhead} holds with $\beta=0$, $\zeta=\varepsilon/2$ and
\begin{equation}\label{oscbad}
                  d\le |a_i^p|\le s\qquad (i\in F_p).
\end{equation}
Fix $s$ and an infinite set on which the claim fails. Within this
set apply Proposition~\ref{unit} at $s/D$ with error $\eta$.
After choosing $n-1$ indices,
thin the remaining tail so that for unit vectors on this fixed
initial segment and the new tail,
\begin{equation}\label{tailosc}
 \|P_Fu\|\le2+\varepsilon/2
 \quad\text{if } F\text{ lies in the tail and }
 \eta/(Dn)\le |a_i|\le s\quad(i\in F).
\end{equation}
Indeed, for $d=\eta/(Dn)\le s$, witnesses in every infinite
subset of the tail would yield the required front of shortest
initial segments with \eqref{oscbad}. For $d>s$ the estimate is
automatic. Keep the first index of this tail and repeat.

On the selected sequence take a finitely supported unit vector and
a set $E$ with $\osc(a,E)\le D$. Remove zero coefficients from $E$.
If $E\ne\varnothing$, put $m=\max_{i\in E}|a_i|$.
For $m\ge s$, $\min_{i\in E}|a_i|\ge s/D$ and the first selection
applies. For $m<s$ take $n=\lceil\eta/m\rceil$. Then
\[
 (n-1)m<\eta,\qquad
 \min_{i\in E}|a_i|\ge m/D\ge\eta/(Dn),
\]
and hence
\[
 \|P_Eu\|\le(n-1)m+\|P_{E\cap[n,\infty)}u\|
 \overset{\text{\eqref{tailosc}}}{\le}(n-1)m+2+\varepsilon/2<2+\varepsilon .
\]
This contradiction proves the claim.

Apply the claim with $s=1$ and use Lemma~\ref{fixed} to obtain
$M_0$ and $B=36/d_0$, where $d_0$ is the resulting lower threshold.
Inside $M_0$ repeat the claim with $s=\varepsilon/(8B)$.
Keeping \eqref{oscbad}, apply Lemma~\ref{fixed} again to obtain
$M\subseteq M_0$ and a bound $h$ for $|D_p|$.

Use \eqref{qsmall} from the first application on $M$ with $r=h$.
For $p$ in the second front contained in the resulting set,
\eqref{qpart} with $\beta=0$ gives the contradiction
\[
 \frac{\varepsilon}{4}<\frac{\varepsilon}{2}-6\eta
 \overset{\text{\eqref{qpart}}}{<}\|P_{D_p}u_p\|
 \overset{\text{\eqref{qsmall}}}{\le}B\max_{i\in D_p}|a_i^p|
 \overset{\text{\eqref{oscbad}}}{\le}Bs=\frac{\varepsilon}{8}.
\]

For sharpness, suppose $C$ works for all $D$. Taking $D=1/\delta$
gives
\[
 \|a\|_\infty\le1,\quad E\subseteq\{i:|a_i|\ge\delta\}
 \quad\Longrightarrow\quad \osc(a,E)\le1/\delta ,
\]
and hence $K(\delta)\le C$ for every $\delta$. Theorem~\ref{main}
forces $C\ge2$.
\end{proof}


\begin{thebibliography}{99}
\bibitem{aa}
F. Albiac and J. L. Ansorena,
\href{https://doi.org/10.1090/pspum/106/01925}{\emph{On the quasi-greedy basic sequence problem}},
in \emph{Geometry of Banach Spaces and Related Fields},
Proc. Sympos. Pure Math., vol.~106, Amer. Math. Soc., Providence, RI, 2024, 5--25.
\bibitem{aab}
F. Albiac, J. L. Ansorena and M. Berasategui,
\href{https://doi.org/10.1016/j.jfa.2024.110594}{\emph{Linear versus nonlinear forms of partial unconditionality of bases}},
J. Funct. Anal. \textbf{287} (2024), no.~9, Paper No. 110594.
\bibitem{aat}
F. Albiac, J. L. Ansorena and V. Temlyakov,
\href{https://doi.org/10.1016/j.jat.2024.106141}{\emph{Twenty-five years of greedy bases}},
J. Approx. Theory \textbf{307} (2025), Paper No. 106141.
\bibitem{ak}
F. Albiac and N. J. Kalton,
\href{https://doi.org/10.1007/978-3-319-31557-7}{\emph{Topics in Banach Space Theory}},
2nd ed., Graduate Texts in Math., vol.~233, Springer, Cham, 2016.
\bibitem{arv}
A. D. Arvanitakis,
\href{https://doi.org/10.1090/S0002-9939-05-07948-7}{\emph{Weakly null sequences with an unconditional subsequence}},
Proc. Amer. Math. Soc. \textbf{134} (2006), no.~1, 67--74.
\bibitem{amt}
S. A. Argyros, S. Mercourakis and A. Tsarpalias,
\href{https://doi.org/10.1007/BF02764008}{\emph{Convex unconditionality and summability of weakly null sequences}},
Israel J. Math. \textbf{107} (1998), 157--193.
\bibitem{bc}
K. Beanland and H. V. Chu,
\href{https://doi.org/10.4153/S0008414X23000378}{\emph{Schreier families and $\mathcal F$-(almost) greedy bases}},
Canad. J. Math. \textbf{76} (2024), no.~4, 1379--1399.
\bibitem{bed}
W. Bednorz,
\href{https://doi.org/10.5772/6347}{\emph{Greedy type bases in Banach spaces}},
in \emph{Greedy Algorithms} (W. Bednorz, ed.), InTech, 2008, Ch.~18, 325--356.
\bibitem{bowler}
N. Bowler, C. Elbracht, J. Erde, J. P. Gollin, K. Heuer, M. Pitz and M. Teegen,
\href{https://doi.org/10.1016/j.jctb.2022.05.011}{\emph{Topological ubiquity of trees}},
J. Combin. Theory Ser. B \textbf{157} (2022), 70--95.
\bibitem{cd}
R. M. Causey and S. J. Dilworth,
\href{https://doi.org/10.1090/proc/13004}{\emph{Almost isometric constants for partial unconditionality}},
Proc. Amer. Math. Soc. \textbf{144} (2016), no.~8, 3397--3404.
\bibitem{dosz}
S. J. Dilworth, E. Odell, Th. Schlumprecht and A. Zs\'ak,
\href{https://www.math.uh.edu/~hjm/Vol35-4.html}{\emph{Partial unconditionality}},
Houston J. Math. \textbf{35} (2009), no.~4, 1251--1311.
\bibitem{fol}
G. B. Folland, \emph{Real Analysis:\ Modern Techniques and Their Applications},
2nd ed., Wiley, New York, 1999.
\bibitem{gp}
F. Galvin and K. Prikry,
\href{https://doi.org/10.2307/2272055}{\emph{Borel sets and Ramsey's theorem}},
J. Symbolic Logic \textbf{38} (1973), no.~2, 193--198.
\bibitem{lav}
R. Laver, \emph{Better-quasi-orderings and a class of trees},
in \emph{Studies in Foundations and Combinatorics} (G.-C. Rota, ed.),
Adv. in Math. Suppl. Stud., vol.~1, Academic Press, New York, 1978, 31--48.
\bibitem{lopez}
J. Lopez-Abad,
\href{https://matematicas.unex.es/~extracta/Vol-26-2/26B2LopezAbad.pdf}{\emph{Some problems concerning basic sequences in Banach spaces}},
Extracta Math. \textbf{26} (2011), no.~2, 295--316.
\bibitem{mr}
B. Maurey and H. P. Rosenthal,
\href{https://doi.org/10.4064/sm-61-1-77-98}{\emph{Normalized weakly null sequence with no unconditional subsequence}},
Studia Math. \textbf{61} (1977), no.~1, 77--98.
\bibitem{ros}
H. Rosenthal,
\href{https://doi.org/10.1090/S0894-0347-1994-1242455-4}{\emph{A characterization of Banach spaces containing $c_0$}},
J. Amer. Math. Soc. \textbf{7} (1994), no.~3, 707--748.
\bibitem{tod}
S. Todorcevic,
\href{https://doi.org/10.1515/9781400835409}{\emph{Introduction to Ramsey Spaces}},
Ann. of Math. Stud., vol.~174, Princeton University Press, Princeton, NJ, 2010.
\end{thebibliography}
\end{document}